\documentclass[preprint,11pt,numbers,nopreprintline]{elsarticle}
\usepackage{lmodern}

\usepackage{amsmath,amssymb,amsthm,mathtools}
\usepackage[margin=1in]{geometry}
\usepackage[colorlinks=true,linkcolor=blue,citecolor=blue,urlcolor=blue]{hyperref}

\theoremstyle{plain}
\newtheorem{theorem}{Theorem}[section]

\newtheorem{lemma}[theorem]{Lemma}
\newtheorem{corollary}[theorem]{Corollary}

\theoremstyle{definition}

\newtheorem{remark}[theorem]{Remark}
\newtheorem{example}[theorem]{Example}

\numberwithin{equation}{section}

\newcommand{\FF}{\mathbb{F}}
\newcommand{\ZZ}{\mathbb{Z}}

\newcommand{\Kx}{K^{\times}}
\newcommand{\Ftimes}{F^{\times}}
\DeclareMathOperator{\Aut}{Aut}
\DeclareMathOperator{\Id}{Id}
\DeclareMathOperator{\Hom}{Hom}
\DeclareMathOperator{\Gal}{Gal}
\DeclareMathOperator{\Br}{Br}
\DeclareMathOperator{\Nm}{N}

\DeclareMathOperator{\supp}{supp}
\DeclareMathOperator{\wt}{wt}
\DeclareMathOperator{\res}{res}
\DeclareMathOperator{\infl}{inf}

\newcommand{\cb}{\partial}
\newcommand{\sgr}{K^{\varepsilon}_{\alpha}G}
\newcommand{\Gbar}{\overline{G}}
\newcommand{\Fil}{\mathcal{F}}

\hypersetup{
  pdftitle={Group cohomology and Hamming isometries of crossed products},
  pdfauthor={Noureddine Snanou},
  pdfsubject={Finite group actions, second cohomology and the classification of crossed products}
}

\begin{document}
\begin{frontmatter}
\title{Group cohomology and Hamming isometries of crossed products}
\author{Noureddine Snanou}
\ead{n.snanou@ump.ac.ma}
\affiliation{organization={Department of Mathematics, Faculty of Sciences, Mohammed First University},
  city={Oujda},country={Morocco}}

\begin{keyword}
Crossed product \sep group cohomology \sep Hamming isometry \sep metacyclic group
\MSC[2020] Primary 20J06, 16S35 \sep Secondary 94B05, 11T71
\end{keyword}

\begin{abstract}
In this work, we study crossed products of a finite group over a field as ambient spaces of
twisted skew group codes. We classify these spaces up to Hamming
isometries that fix the coefficient field and examine how the kernel of the
action affects the classification. We consider nilpotent groups, direct products of two cyclic groups, and split
metacyclic groups whose cyclic quotient acts faithfully on a finite field.
\end{abstract}

\end{frontmatter}

\section{Introduction and preliminaries}\label{intro}

A group code is a left ideal of the group algebra $KG$, where $G$ is a
finite group and $K$ is a field. Several families of codes use the same
basis indexed by $G$ and change the multiplication. In twisted group
algebras the product of two basis elements is multiplied by a scalar given by a
$2$-cocycle \cite{As,dCW,MKON,MN}. In skew group rings the group acts on the
field \cite{DSY,EHM}. Crossed products combine both modifications
\cite{BBCW,DPM,GR}. We take left ideals as codes and use the Hamming
weight with respect to the given basis.
As in \cite[Section~2]{BBCW} and \cite[Section~II-C]{GR}, the ring together with this Hamming
weight is called the ambient space of the codes. Hamming isometries between two ambient spaces are the ring
isomorphisms that fix $K$ pointwise and preserve the Hamming weight
\cite[Section~III]{GR}. A Hamming isometry maps the codes of one ambient space onto the codes of the other, and it
preserves dimensions and the weights of individual codewords.

We write $\Kx=K\setminus\{0\}$ for the multiplicative group of $K$,
$C_n$ for the cyclic group of order $n$, and $\Id_V$ for the identity map on $V$.
Let $\alpha\colon G\to\Aut(K)$ be a group homomorphism, written
$g\mapsto\alpha_g$. Thus $G$ acts on $K$ on the left, with
$\alpha_{gh}=\alpha_g\circ\alpha_h$.
For a fixed action $\alpha$, Ginosar and Rochas Moreno \cite[Theorem~3.5]{GR} show that the isometry classes of ambient spaces are the
orbits of the group $\Aut_\alpha(G)=\{\psi\in\Aut(G)\mid\alpha\circ\psi=\alpha\}$
on the second cohomology group $H^2_\alpha(G,\Kx)$. These orbits are computed for cyclic groups over finite fields in \cite[Theorem~4.4]{GR}.

For a given group and action, applying this criterion requires computing the
cohomology group and the orbits of $\Aut_\alpha(G)$ on it.
In this paper, we describe $H^2_\alpha(G,\Kx)$ through the kernel of the action and reduce the classification to Sylow subgroups for nilpotent groups
( see Theorems~\ref{coh} and~\ref{nilp}). For a direct product of two cyclic groups, one acting faithfully and the other
trivially, we give a normal form over arbitrary fields and determine when
two such forms are Hamming isometric (Theorem~\ref{abelian}).

Finally, let $G=C_m\rtimes C_n$, where $C_m=\langle y\rangle$ and
$C_n=\langle x\rangle$. The action of $C_n$ on $C_m$ is given by
$xyx^{-1}=y^k$ for an integer $k\geq1$ with $k^n\equiv1\pmod m$.
Let $q$ be a prime power and let $G$ act on $K=\FF_{q^n}$ by
$\alpha_y=\Id_K$ and $\alpha_x(a)=a^q$.
We give an explicit isomorphism from $H^2_\alpha(G,\Kx)$ to the group
of $\gcd(m,q-k)$-th roots of unity and obtain one isometry class for each
positive divisor of $\gcd(m,q-k)$ (Theorem~\ref{meta}).
Bhowmick et al. computes the second cohomology group and describe the
components of twisted group algebras of $C_p\rtimes C_s$ over finite fields
\cite[Theorems~2.3 and~4.5]{BDM}. They take $p$ to be an odd prime and
$s$ a divisor of $p-1$. The conjugation action of $C_s$ on $C_p$ is faithful,
and the action on the coefficient field is trivial.
In Theorem~\ref{meta}, $C_n$ acts faithfully on $K$, and $m$
may be composite.

We now return to an arbitrary finite group $G$ acting on a field $K$ via
$\alpha$. Put
$N=\ker\alpha$, $\Gbar=G/N$ and
$$
  F=K^G=\{a\in K\mid \alpha_g(a)=a\ \text{for all}\ g\in G\}.
$$
By Artin's fixed field theorem, $K/F$ is a finite Galois
extension with $\Gal(K/F)\cong\Gbar$. The norm map
$\Nm_{K/F}\colon\Kx\to\Ftimes$ is given by
$$
  \Nm_{K/F}(a)=\prod_{\sigma\in\Gal(K/F)}\sigma(a).
$$

A normalized $2$-cocycle for $\alpha$ is a map
$\varepsilon\colon G\times G\to\Kx$ with
$$
  \varepsilon(1,g)=\varepsilon(g,1)=1,\qquad
  \varepsilon(g,h)\varepsilon(gh,k)=\alpha_g(\varepsilon(h,k))\,\varepsilon(g,hk)
$$
for all $g,h,k\in G$. For finite $K$, Duarte et al.~\cite[equation~(1)]{DPM}
call such a map a normalized twisting.
For a map $\delta\colon G\to\Kx$ with $\delta(1)=1$ we put
$(\cb\delta)(g,h)=\delta(g)\alpha_g(\delta(h))\delta(gh)^{-1}$. The $2$-cocycles
$\varepsilon$ and $\varepsilon\cdot\cb\delta$ are called cohomologous. The classes
$[\varepsilon]$ of normalized $2$-cocycles form the second cohomology group
$H^2_\alpha(G,\Kx)$ of $G$ with coefficients in $\Kx$, on which $G$ acts through
$\alpha$. For $H\le G$ we write $\res^G_H$ for the restriction map to $H$.
More generally, if a group $Q$ acts on an abelian group $A$, we write
$H^i(Q,A)$ for its $i$-th cohomology group with coefficients in $A$ and
$$
  A^Q=\{a\in A\mid x\cdot a=a\ \text{for all }x\in Q\}
$$
for the subgroup of fixed elements. Since $N=\ker\alpha$, it acts trivially on $\Kx$, and
$\Gbar$ acts on $\Kx$ by $(gN)\cdot a=\alpha_g(a)$.

The crossed product $R=\sgr$ is the ring with left $K$-basis
$(u_g)_{g\in G}$, with $u_1=1$, and with the multiplication
\begin{equation}\label{mult}
  (au_g)(cu_h)=a\,\alpha_g(c)\,\varepsilon(g,h)\,u_{gh}
\end{equation}
for all $a,c\in K$ and $g,h\in G$. The $2$-cocycle identity is equivalent
to associativity, and $u_1$ is the unit because $\varepsilon$ is normalized.
Every $x\in R$ is written uniquely as
$x=\sum_{g\in G}x_gu_g$ with $x_g\in K$. The support and the Hamming weight of $x$ are
$$
  \supp(x)=\{g\in G\mid x_g\neq 0\},\qquad \wt(x)=|\supp(x)|.
$$

For each $t\in G$ put $R_t=Ku_t$. By \eqref{mult},
$$
 R=\bigoplus_{t\in G}R_t,\qquad R_sR_t=R_{st},\qquad R_1=K.
$$
This is the $G$-grading of $R$. Following the terminology of
\cite{EK}, we call the spaces $R_t$
the homogeneous components of $R$. An element is homogeneou if it
belongs to some $R_t$. For $0\ne x\in R_t$, the index $t$ is unique.
We call it the degree of $x$ and write $\deg(x)=t$. We assign no degree to $0$.

For example, $a u_t$ has degree $t$ if $a\in\Kx$, whereas $u_s+u_t$ is
not homogeneous if $s\ne t$. A nonzero word is homogeneous exactly when
it has weight $1$. Its degree is then the unique element of its support.
Two such words have the same degree if and only if one is a left scalar
multiple of the other.

If $\deg(x)=t$, both $xu_{t^{-1}}$ and $u_{t^{-1}}x$ lie in $\Kx$,
so $x$ has a right inverse and a left inverse. Hence $x$ is a unit.
For nonzero homogeneous $x,y$, formula~\eqref{mult} gives
$$
 \deg(xy)=\deg(x)\deg(y),\qquad \deg(x^{-1})=\deg(x)^{-1}.
$$

As in \cite{BBCW}, we use $R$ with the basis $(u_g)_{g\in G}$ as an ambient space. If we put $n=|G|$ and fix an enumeration
$G=\{g_1,\dots,g_n\}$, then $R$ is identified with $K^n$ through $x\mapsto(x_{g_1},\dots,x_{g_n})$, and $\wt$
becomes the usual Hamming weight of $K^n$. A twisted skew group code is a
left ideal $C$ of $R$. Its length is $n$, its dimension is $\dim_KC$, and if
$C\neq0$ its minimum distance $d(C)$ is the smallest weight of a nonzero element
of $C$.

For finite $K$, these are the left crossed product codes of
Duarte et al.~\cite{DPM}.
Behajaina et al.~\cite[equation~(1)]{BBCW} assume that $\varepsilon$
takes its values in the fixed field $F$. We use their term twisted skew group code for arbitrary normalized $2$-cocycles
for $\alpha$. Examples~\ref{dihedral} and~\ref{frob21} give cohomology classes with no representative taking values in $\Ftimes$.

For the trivial action $\alpha=1$ we obtain twisted group codes
\cite{As,MKON}. De la Cruz and Willems define these codes using right
ideals and explain that their results also hold for left ideals
\cite{dCW}.
For the duals of twisted group codes see \cite[Definition~4.1 and Theorem~4.2]{MN}.
For $\varepsilon=1$ we obtain skew group codes
\cite{DSY,EHM}. For cyclic $G$, a change to a power basis gives skew
constacyclic codes \cite[equations~(39)--(41)]{GR}. For finite $K$ and
fixed-field-valued $2$-cocycles see also \cite[Proposition~2.3]{BBCW}. For $\alpha=1$ and cyclic
$G$, the constacyclic codes over a finite commutative ring are realized as ideals
of twisted group rings in \cite[Theorem~2.1]{As}.

Let $K^{\varepsilon'}_\beta H$ be a second crossed product. By \cite[Lemma~3.2]{GR}, every Hamming
isometry $\varphi\colon K^\varepsilon_\alpha G\to K^{\varepsilon'}_{\beta}H$ has the form
$$
  \varphi(u_g)=\delta(g)\,\widetilde u_{\psi(g)}\qquad (g\in G),
$$
where $(\widetilde u_h)_{h\in H}$ is the basis of $K^{\varepsilon'}_{\beta}H$,
$\psi\colon G\to H$ is a group isomorphism with $\beta\circ\psi=\alpha$, and
$\delta\colon G\to\Kx$ satisfies $\delta(1)=1$. Since $\varphi$ fixes $K$
pointwise, it maps $\sum_gx_gu_g$ to $\sum_gx_g\delta(g)\widetilde u_{\psi(g)}$.
In particular, $\deg(\varphi(x))=\psi(\deg(x))$ for every nonzero
homogeneous $x$. The map $\varphi$ sends each code $C$ of $K^\varepsilon_\alpha G$ onto a code $\varphi(C)$ of
$K^{\varepsilon'}_{\beta}H$, and $\varphi(C)$ is obtained from $C$ by moving the
coordinate at $g$ to the position $\psi(g)$ and multiplying it by $\delta(g)$. Thus
$C$ and $\varphi(C)$ are monomially equivalent.

For a group isomorphism $\psi\colon G\to H$ with $\beta\circ\psi=\alpha$,
the pullback of $\varepsilon'$ along $\psi$ is the $2$-cocycle
$$
  (\psi^*\varepsilon')(g,h)=\varepsilon'(\psi(g),\psi(h))
  \qquad(g,h\in G).
$$
On cohomology classes we write $\psi^*[\varepsilon']=[\psi^*\varepsilon']$.
Ginosar and Rochas Moreno proved that two crossed products $K^\varepsilon_\alpha G$ and
$K^{\varepsilon'}_{\beta}H$ are Hamming isometric if and only if there is a group
isomorphism $\psi\colon G\to H$ with $\beta\circ\psi=\alpha$ and
$[\varepsilon]=\psi^*[\varepsilon']$ in $H^2_\alpha(G,\Kx)$ \cite[Lemmas~3.1--3.2]{GR}.

In particular, let $H=G$ and $\beta=\alpha$.
For a map $\delta\colon G\to\Kx$ with $\delta(1)=1$, the $K$-linear map
$$
  \varphi_\delta\colon K^{\varepsilon'}_\alpha G
  \longrightarrow K^\varepsilon_\alpha G,
  \qquad \widetilde u_g\longmapsto\delta(g)u_g,
$$
is a Hamming isometry if and only if
\begin{equation}\label{scale}
  \varepsilon'=\varepsilon\cdot\cb\delta.
\end{equation}

For finite $K$, cyclic $G$ and $\alpha=1$, the orbit count in
\cite[Corollary~4.5]{GR} recovers the number of
isometry classes of constacyclic ambient spaces found by Chen et al.~\cite[Theorem~3.2]{CFLL}. For skew constacyclic codes of length $n$ over
$\FF_q$ with $\sigma\in\Aut(\FF_q)$, Ou-azzou et al.~\cite[Definition~4]{ONA}
compare the
quotients $\FF_q[x,\sigma]/\langle x^n-\lambda\rangle$, $\lambda\in\FF_q^\times$,
by Hamming isometries which fix $\FF_q$ pointwise. Here $xa=\sigma(a)x$
for $a\in\FF_q$. We consider the ring case
$\sigma(\lambda)=\lambda$ and $\sigma^n=\Id_{\FF_q}$. Then $x^n-\lambda$ is
central, and the quotient is a crossed product of $C_n$. These
crossed products are classified in \cite[Theorem~4.4]{GR} for isometries
fixing the field pointwise.

The paper is organized as follows. Section~\ref{cohomology} relates $H^2_\alpha(G,\Kx)$ to the kernel of the action.
In Section~\ref{nilpotent} we reduce the classification for nilpotent groups
to their Sylow subgroups. Section~\ref{cyclicfactor} studies direct products
of two cyclic groups, one acting faithfully and the other trivially.
Section~\ref{metacyclic} determines the isometry classes for split metacyclic
groups over finite fields.

\section{The cohomology of the ambient spaces}\label{cohomology}

Since $N=\ker\alpha$ acts trivially on $K$, we have
$M=\Hom(N,\Kx)=H^1(N,\Kx)$. For $\overline g\in\Gbar=G/N$, choose
$g\in G$ with $\overline g=gN$. We cal $g$ a \emph{lift} of $\overline g$.
For $\chi\in M$ and a $2$-cocycle $\varepsilon'$ on $N$, put
$$
\begin{aligned}
 (\overline g\cdot\chi)(\ell)
   &=\alpha_g\bigl(\chi(g^{-1}\ell g)\bigr),\\
 \varepsilon'_g(\ell,\ell')
   &=\alpha_g\bigl(\varepsilon'(g^{-1}\ell g,g^{-1}\ell'g)\bigr)
   \qquad(\ell,\ell'\in N).
\end{aligned}
$$
The action on $H^2(N,\Kx)$ is given by
$\overline g\cdot[\varepsilon']=[\varepsilon'_g]$.

Any other lift of $\overline g$ has the form $gn$ with $n\in N$.
Then $\alpha_{gn}=\alpha_g$ and
$(gn)^{-1}\ell(gn)=n^{-1}(g^{-1}\ell g)n$.
Since $\chi(n^{-1}xn)=\chi(x)$ for every $x\in N$, both lifts give
the same character. Conjugation by $n$ fixes every class in $H^2(N,\Kx)$
\cite[Chapter~III, Proposition~8.3]{Bro}.
Hence $[\varepsilon'_{gn}]=[\varepsilon'_g]$,
so the action of $\Gbar$ on $H^2(N,\Kx)$ is
independent of the chosen lift.

Tahara \cite[Theorem~2(I)]{Tahara} studied a finite semidirect product $G_0=L\rtimes T$ acting
trivially on an abelian group $A$. He proved that
$$
  H^2(G_0,A)\cong H^2(T,A)\oplus U,\qquad
  U=\ker\bigl(\res^{G_0}_T\colon H^2(G_0,A)\to H^2(T,A)\bigr).
$$
A class in $H^2(L,A)^T$ extends to $G_0$ if it is the restriction of a
class in $H^2(G_0,A)$. Tahara's exact sequence shows that this holds
if and only if the class lies in the kernel of his map
$H^2(L,A)^T\to H^2(T,\Hom(L,A))$
\cite[Theorem~2(II)]{Tahara}. When $L$ and $T$ are cyclic,
Tahara computes $U$ and gives an explicit formula for this map
\cite[Theorems~7 and~8]{Tahara}.

Here $G$ may act nontrivially on $\Kx$, and the extension
$1\to N\to G\to\Gbar\to 1$ need not split. To determine which classes
on $N$ extend to $G$, we use the Lyndon--Hochschild--Serre spectral sequence
\cite[Spectral Sequence~6.8.2]{Wei}
$$
  E_2^{p,q}=H^p\bigl(\Gbar,H^q(N,\Kx)\bigr)
  \Longrightarrow H^{p+q}_\alpha(G,\Kx).
$$
For each integer $r\geq 2$, the spectral sequence consist
at stage $r$ of abelian groups $E_r^{p,q}$, which are trivial
if $p<0$ or $q<0$, together with homomorphisms
$$
  d_r^{p,q}\colon E_r^{p,q}\longrightarrow E_r^{p+r,q-r+1},
$$
called \emph{differentials}. At $E_r^{p,q}$ they have the form
$$
 E_r^{p-r,q+r-1}\xrightarrow{\ d_r^{p-r,q+r-1}\ } E_r^{p,q}
 \xrightarrow{\ d_r^{p,q}\ } E_r^{p+r,q-r+1}.
$$
The image of the first map lies in the kernel of the second, and
$E_{r+1}^{p,q}\cong\ker d_r^{p,q}/\operatorname{im}d_r^{p-r,q+r-1}$
\cite[Dual Definition~5.2.3]{Wei}.
In particular, if the incoming differential is trivial, then
$E_{r+1}^{p,q}\cong\ker d_r^{p,q}$. For fixed $p,q$ and sufficiently
large $r$, both maps are zero. The groups $E_r^{p,q}$ then stabilize.
We denote their stable value by $E_\infty^{p,q}$
\cite[Bounded Convergence~5.2.5]{Wei}.

Let $\pi\colon G\to\Gbar$ be the quotient map. Inflation sends
$[\varpi]\in H^2(\Gbar,\Kx)$ to $[\widetilde\varpi]\in H^2_\alpha(G,\Kx)$,
where $\widetilde\varpi(g,h)=\varpi(\pi(g),\pi(h))$.

Write $\Br(F)$ for the Brauer group of $F$. The relative Brauer group
$$
  \Br(K/F)=\ker\bigl(\Br(F)\longrightarrow\Br(K)\bigr)
$$
consists of the classes of finite-dimensional central simple
$F$-algebras $B$ split by $K$, that is, $B\otimes_F K\cong M_r(K)$ for some $r\ge1$.

\begin{theorem}\label{coh}
There is a filtration
$$
  H^2_\alpha(G,\Kx)=\Fil^0\supseteq\Fil^1\supseteq\Fil^2\supseteq\Fil^3=1
$$
with the following properties.
\begin{enumerate}[(i)]
\item $\Fil^1$ is the kernel of the restriction map $\res^G_N$ from
$H^2_\alpha(G,\Kx)$ to $H^2(N,\Kx)$, and the image of this restriction lies in
$H^2(N,\Kx)^{\Gbar}$.
\item $\Fil^1/\Fil^2$ is isomorphic to the kernel of
$d_2^{1,1}\colon H^1(\Gbar,M)\to H^3(\Gbar,\Kx)$.
\item $\Fil^2=\operatorname{im}(\infl)$, where
$\infl\colon H^2(\Gbar,\Kx)\to H^2_\alpha(G,\Kx)$ and
$H^2(\Gbar,\Kx)\cong\Br(K/F)$.
\item If $K$ is finit, then $\Fil^2=1$ and there is an exact sequence
$$
  1\longrightarrow H^1(\Gbar,M)\longrightarrow H^2_\alpha(G,\Kx)
  \xrightarrow{\ \res^G_N\ }H^2(N,\Kx)^{\Gbar}\xrightarrow{\ d_2^{0,2}\ }H^2(\Gbar,M).
$$
\end{enumerate}
\end{theorem}

\begin{proof}
In degree $2$, the Lyndon--Hochschild--Serre spectral sequence gives the
stated filtration with $\Fil^p/\Fil^{p+1}\cong E_\infty^{p,2-p}$ for
$p=0,1,2$ \cite[Example~5.2.6]{Wei}. Its two edge maps are restriction
to $N$ and inflation from $\Gbar$ \cite[Spectral Sequence~6.8.2]{Wei}.
Since $N$ acts trivially on $\Kx$, we have
$$
  E_2^{p,0}=H^p(\Gbar,\Kx),\qquad E_2^{p,1}=H^p(\Gbar,M),\qquad
  E_2^{0,2}=H^2(N,\Kx)^{\Gbar}.
$$
\begin{enumerate}[(i)]
\item Restriction is the composite
$$
  H^2_\alpha(G,\Kx)\longrightarrow H^2_\alpha(G,\Kx)/\Fil^1
  \cong E_\infty^{0,2}\hookrightarrow E_2^{0,2}=H^2(N,\Kx)^{\Gbar}.
$$
Hence its kernel is $\Fil^1$.
\item For $r\ge2$, the differential into $E_r^{1,1}$ has source
$E_r^{1-r,r}=1$. The target of $d_r^{1,1}$ is $E_r^{1+r,2-r}=1$
for $r\ge3$. Thus
$$
  \Fil^1/\Fil^2\cong E_\infty^{1,1}
  =\ker\bigl(d_2^{1,1}\colon H^1(\Gbar,M)\to H^3(\Gbar,\Kx)\bigr).
$$
\item Inflation is the composite $E_2^{2,0}\twoheadrightarrow E_\infty^{2,0}\cong\Fil^2\hookrightarrow H^2_\alpha(G,\Kx)$. As $\Gbar\cong\Gal(K/F)$, we have
$H^2(\Gbar,\Kx)\cong\Br(K/F)$ \cite[Theorem~29.12]{Rei}.
\item[(iv)] Suppose that $K$ is finite. Then $\Gbar\cong\Gal(K/F)$ is cyclic.
Since the norm is surjective, \cite[equation~(44)]{GR} gives
$H^2(\Gbar,\Kx)\cong\Ftimes/\Nm_{K/F}(\Kx)=1$. Thus $\Fil^2=1$ by (iii).
By \cite[Chapter~III, Section~1, Example~2]{Bro},
$H^3(\Gbar,\Kx)\cong H^1(\Gbar,\Kx)$.
Hilbert's Theorem~90 \cite[Theorem~6.4.7]{Wei} gives $H^1(\Gbar,\Kx)=1$.
Thus $E_2^{3,0}=H^3(\Gbar,\Kx)=1$ and then $d_2^{1,1}$ is trivial.
Parts (i) and (ii) give
$H^1(\Gbar,M)\cong\Fil^1=\ker(\res^G_N)$. Composing this isomorphism
with the inclusion of $\Fil^1$ into $H^2_\alpha(G,\Kx)$ gives the map
from $H^1(\Gbar,M)$ in~(iv).

To compute $\operatorname{im}(\res^G_N)$, consider $E_r^{0,2}$.
The incoming differential has source $E_r^{-r,r+1}=1$ for every $r\ge2$.
For $r=2$, the outgoing differential is
$$
  d_2^{0,2}\colon H^2(N,\Kx)^{\Gbar}\longrightarrow H^2(\Gbar,M).
$$
The target of $d_3^{0,2}$ is $E_3^{3,0}=1$ since $E_2^{3,0}=1$.
For $r\ge4$ the target $E_r^{r,3-r}$ is also trivial.
Hence $\operatorname{im}(\res^G_N)=E_\infty^{0,2}=\ker d_2^{0,2}$.\qedhere
\end{enumerate}
\end{proof}

For finite $K$, Theorem~\ref{coh}(iv) gives a direct test for extension.
A class $c\in H^2(N,\Kx)^{\Gbar}$ is the restriction of a class on $G$
if and only if $d_2^{0,2}(c)=1$. If one such class on $G$ exists, all the
others are obtained by multiplying it by elements of the image of
$H^1(\Gbar,M)$.

If $K$ is finite and $\alpha$ is faithful, then $N=1$ and part~(iv) gives
$H^2_\alpha(G,\Kx)=1$. By \eqref{scale}, every crossed product is then
Hamming isometric to $K_\alpha G$. Since the action is faithful,
$K_\alpha G$ is simple by \cite[Theorem~2.7]{Mont}.
The action on $K$ gives a unital homomorphism
$$
 K_\alpha G\longrightarrow\operatorname{End}_F(K),\qquad
 \sum_g a_gu_g\longmapsto\Bigl(z\longmapsto\sum_g a_g\alpha_g(z)\Bigr).
$$
It is injective by simplicity. Both sides have $F$-dimension $|G|^2$,
so $K_\alpha G\cong M_{|G|}(F)$ as $F$-algebras.

For the trivial action $\alpha=1$, restriction to $N=G$ is the
identity on $H^2(G,\Kx)$.

Let $Q$ be a finite group acting on a finite abelian group $A$.
Recall that $H^2(Q,A)$ classifies extensions of $Q$ by $A$ inducing this
action \cite[Theorem~6.6.3]{Wei}. If $\gcd(|Q|,|A|)=1$, every such
extension splits by the Schur--Zassenhaus theorem
\cite[Theorem~6.6.9]{Wei}. Hence $H^2(Q,A)=1$.
For finite $K$, it suffices to require that $|\Kx|$ be coprime to
the order of $N=\ker\alpha$.

\begin{corollary}\label{coprime}
Let $K$ be finite with $\gcd(|N|,|K|-1)=1$. Then $H^2_\alpha(G,\Kx)=1$. Hence
every crossed product $\sgr$ is Hamming isometric to the skew group ring
$K_\alpha G$, and every twisted skew group code of $\sgr$ is monomially
equivalent to a skew group code of $K_\alpha G$.
\end{corollary}

\begin{proof}
Apply the preceding observation with $Q=N$ and $A=\Kx$. Since
$|\Kx|=|K|-1$, we get $H^2(N,\Kx)=1$. Also $M=\Hom(N,\Kx)=1$,
because the order of the image of any homomorphism $N\to\Kx$ divides
both $|N|$ and $|K|-1$. Theorem~\ref{coh}(iv) now gives
$H^2_\alpha(G,\Kx)=1$. Thus $\varepsilon=\cb\delta$ for some $\delta\colon G\to\Kx$ with
$\delta(1)=1$. Let $(u'_g)_{g\in G}$ be the basis of $K_\alpha G$.
By \eqref{scale}, the map $u_g\mapsto\delta(g)u'_g$ extends to a Hamming
isometry $\sgr\to K_\alpha G$. It sends left ideals to left ideals
and multiplies each coordinate by a nonzero scalar. This proves the
monomial equivalence.
\end{proof}

For $\alpha=1$ we have $N=G$, so the coprimality condition is the
classical one. For a nontrivial action it can be strictly weaker.
For example, let $S_3$ act on $\FF_9$ via the sign map.
Even permutations act trivially and odd permutations act by $a\mapsto a^3$. Then $N=A_3$ and
$$
  \gcd(|N|,|\FF_9^\times|)=\gcd(3,8)=1,\qquad
  \gcd(|S_3|,|\FF_9^\times|)=\gcd(6,8)=2.
$$
Hence Corollary~\ref{coprime} gives $H^2_\alpha(S_3,\FF_9^\times)=1$.
The two cases in Example~\ref{frob21} show that the hypothesis is
not necessary and that $|F|-1$ cannot replace $|K|-1$.

In the next example, the restriction map in Theorem~\ref{coh}(iv)
is neither injective nor surjective, and $d_2^{0,2}$ is nontrivial.
\begin{example}\label{f9}
Let $K=\FF_9=\FF_3(i)$ with $i^2=-1$. Let
$A=\langle g\rangle\times\langle h\rangle\cong C_2\times C_2$ act by
$\alpha_g(a)=a^3$ and $\alpha_h=\Id_K$. Then $N=\langle h\rangle$, $F=\FF_3$ and
$\Gbar\cong C_2$. Evaluation at $h$ identifies $M=\Hom(N,\Kx)$
with $\{1,-1\}$, since $h^2=1$. As $g$ commutes with $h$ and
$\alpha_g$ fixes $1$ and $-1$, the action of $\Gbar$ on $M$ is trivial.
Thus $H^1(\Gbar,M)\cong\Hom(C_2,M)$ has order $2$. Theorem~\ref{abelian}(i)
gives $H^2_\alpha(A,\Kx)\cong\FF_3^\times/(\FF_3^\times)^2$, of order $2$, with
the nontrivial class represented by commuting lifts $u_g,u_h$ with
$u_g^2=1$ and $u_h^2=-1$. Its restriction to
$N$ is trivial, because $-1=i^2$ is a square in $K$. So
$H^2_\alpha(A,\Kx)=\Fil^1\cong H^1(\Gbar,M)$, in accordance with
Theorem~\ref{coh}(iv). The restrictions to $\langle g\rangle$ and $\langle gh\rangle$ are
also trivial, since both subgroups act faithfully \cite[equation~(44)]{GR}.

To compute $d_2^{0,2}$, note that
$H^2(N,\Kx)\cong\Kx/(\Kx)^2$ has order $2$, so $\Gbar$ acts trivially on it.
As $\Gbar\cong C_2$ acts trivially on $M$, the norm is
$\Nm_{\Gbar}(\chi)=\prod_{\sigma\in\Gbar}(\sigma\cdot\chi)=\chi^2$.
Both elements of $M$ have square $1$, so $M^2=\{1\}$.
By \cite[Chapter~III, Section~1, Example~2]{Bro}, we have
$H^2(\Gbar,M)\cong M^{\Gbar}/\Nm_{\Gbar}(M)=M/M^2\cong C_2$.
Since $\res^A_N$ has
trivial image, Theorem~\ref{coh}(iv) gives $\ker d_2^{0,2}=1$.
Hence $d_2^{0,2}$ is bijective. The nontrivial class on $N$ is
$\Gbar$-invariant but does not extend to $A$.
\end{example}

The following example shows that the restriction map
in Theorem~\ref{coh}(iv) can be an isomorphism and
that a cohomology class need not have a representative
with values in $\Ftimes$.
\begin{example}\label{dihedral}
Let $q$ be a prime power, let $m>1$ be an odd divisor of $q+1$, and let
$G=D_{2m}=\langle r,s\mid r^m=s^2=1,\ srs^{-1}=r^{-1}\rangle$ act on
$K=\FF_{q^2}$ by $\alpha_r=\Id_K$ and $\alpha_s(a)=a^q$. Then $N=\langle r\rangle$,
$F=\FF_q$ and $\Gbar\cong C_2$. The group $M=\Hom(N,\Kx)$ is cyclic of order $m$,
because $m$ divides $q^2-1$, and $\overline s$ sends $\chi$ to
$r\mapsto\chi(r)^{-q}=\chi(r)$, because $\chi(r)^{q+1}=1$. So $\Gbar$ acts
trivially on $M$. Since $m$ is odd, squaring is a bijection on $M$.
This time $M^2=M$. The cyclic group formula
\cite[Chapter~III, Section~1, Example~2]{Bro} gives
$$
  H^1(\Gbar,M)\cong\Hom(C_2,M)=1,\qquad H^2(\Gbar,M)\cong M/M^2=1 .
$$
By Theorem~\ref{coh}(iv), the restriction
$H^2_\alpha(G,\Kx)\to H^2(N,\Kx)^{\Gbar}$ is an isomorphism. By
\cite[equation~(44)]{GR}, $H^2(N,\Kx)\cong\Kx/(\Kx)^m$, which is cyclic of order
$m$, the class of a $2$-cocycle being given by the $m$-th power of a lift of $r$.
Conjugation by $s$ inverts $r$, which raises classes to the power $-1$
\cite[equation~(50)]{GR}, and $\alpha_s$ raises them to the power $q$. So
$\overline s$ acts by $c\mapsto c^{-q}=c\cdot c^{-(q+1)}$, which is trivial
modulo $(\Kx)^m$. Hence
$$
  H^2_\alpha(D_{2m},\Kx)\ \cong\ H^2(N,\Kx)\ \cong\ C_m .
$$
Every automorphism $\psi$ of $D_{2m}$ satisfies $\alpha\circ\psi=\alpha$, and it
acts on $H^2(N,\Kx)$ through $\psi(r)=r^a$, that is by $c\mapsto c^a$
\cite[equation~(50)]{GR}. As the restriction is an equivariant isomorphism,
\cite[Theorem~3.5]{GR} shows that the crossed products of $D_{2m}$ for this
action form exactly as many Hamming isometry classes as $m$ has positive
divisors. Theorem~\ref{meta}, applied with $n=2$ and $k=m-1$, gives the same
number of classes, and it also applies to even divisors $m$ of $q+1$, see
Example~\ref{d8}. Suppose now that $\varepsilon$ takes its values in $\Ftimes$. Then so does
$u_r^m=\prod_{i=1}^{m-1}\varepsilon(r^i,r)$ \cite[equation~(39)]{GR}. Any common
divisor of $m$ and $q-1$ divides $(q+1)-(q-1)=2$, and $m$ is odd, so
$\gcd(m,q-1)=1$ and every element of $\Ftimes$ is an $m$-th power in $\Ftimes$.
Hence the restriction of $[\varepsilon]$ to $N$ is trivial, and $[\varepsilon]=1$. So the
$m-1$ nontrivial classes have no representative with values in $\Ftimes$, and
these ambient spaces lie outside the setting of \cite{BBCW}.
\end{example}

We illustrate Corollary~\ref{coprime} with a faithful action for which
every nonzero twisted skew group code is maximum distance separable (MDS).

\begin{example}\label{f8}
Let $K=\FF_8$ and let a generator of $G=C_3$ act by $a\mapsto a^2$.
The action is faithful, so Corollary~\ref{coprime} gives
$H^2_\alpha(C_3,\Kx)=1$ and a Hamming isometry from $R$ to $K_\alpha C_3$.
By \cite[Theorem~2.7]{Mont}, $K_\alpha C_3\cong M_3(\FF_2)$. Its left
ideals correspond to the subspaces of $\FF_2^3$. Thus $R$ has $7$ codes of
$K$-dimension $1$ and $7$ of $K$-dimension $2$. For each such code $C$ of
dimension $k$, apply the uncertainty bound \cite[Theorem~2.4]{BBCW} to its
image in $K_\alpha C_3$. Since the isometry preserves dimension and distance,
$d(C)\ge\lceil 3/k\rceil=4-k$. The Singleton bound gives $d(C)\le4-k$,
so $C$ is MDS. The full code is also MDS.
\end{example}


\section{Nilpotent groups}\label{nilpotent}

For nilpotent groups we can classify Hamming isometries one prime at a time.
For central extensions with abelian torsion kernel, we give a related reduction for upper
isomorphisms when the quotient is finite and nilpotent \cite[Theorem~4.4 and
Proposition~4.5]{Snanou}. Here the action on
$\Kx$ may be nontrivial.

Let $G$ be nilpotent. For each prime $p$, let $G_p$ be its unique Sylow
$p$-subgroup and put $G_{p'}=\prod_{\ell\ne p}G_\ell$ and
$\alpha_p=\alpha|_{G_p}$. Since $G=G_p\times G_{p'}$, every $k\in G_{p'}$
commutes with $G_p$. Thus $k$ acts on a cocycle on $G_p$ only by applying
$\alpha_k$ to its values. In particular,
$$
 H^2_{\alpha_p}(G_p,\Kx)^{G_{p'}}
 =\{[\varepsilon']\in H^2_{\alpha_p}(G_p,\Kx)\mid
 [\alpha_k\circ\varepsilon']=[\varepsilon']\text{ for all }k\in G_{p'}\}.
$$
For an abelian group $A$ of bounded exponent, $A_{(p)}$ denotes its
$p$-primary component.

\begin{theorem}\label{nilp}
Let $G$ be nilpotent.
\begin{enumerate}[(i)]
\item The restriction maps induce an isomorphism
$$
  H^2_\alpha(G,\Kx)\ \cong\ \prod_{p\mid |G|}H^2_{\alpha_p}(G_p,\Kx)^{G_{p'}} .
$$
\item $\Aut_\alpha(G)=\prod_{p\mid |G|}\Aut_{\alpha_p}(G_p)$, and the
isomorphism of (i) is equivariant.
\item For fixed $G$ and $\alpha$, the Hamming isometry classes of the
crossed products $\sgr$ are in bijection with
$$
  \prod_{p\mid |G|}\left(H^2_{\alpha_p}(G_p,\Kx)^{G_{p'}}\big/\Aut_{\alpha_p}(G_p)\right).
$$
\item Let $G'$ be a second nilpotent group with an action $\beta$ on $K$
and a normalized $2$-cocycle $\varepsilon'$. Then $\sgr$ and $K^{\varepsilon'}_{\beta}G'$ are
Hamming isometric if and only if, for every prime $p$, the crossed products
$K^{\varepsilon_p}_{\alpha_p}G_p$ and $K^{\varepsilon'_p}_{\beta_p}G'_p$ of the Sylow
$p$-subgroups are Hamming isometric, where $\varepsilon_p$ and $\varepsilon'_p$ are the
restrictions of $\varepsilon$ and $\varepsilon'$.
\end{enumerate}
\end{theorem}

\begin{proof}
\begin{enumerate}[(i)] 
\item Put $V=\Kx$, with the action $\alpha$. By
\cite[Chapter~III, Corollary~10.2]{Bro}, the group $H^2_\alpha(G,V)$ is
annihilated by $|G|$, so it is the direct product of its $p$-primary components
$H^2_\alpha(G,V)_{(p)}$ for the primes $p$ dividing $|G|$. Fix such a prime $p$, since $G_p$ is normal in $G$, by \cite[Chapter~III, Theorem~10.3]{Bro}, the restriction $\res^G_{G_p}$ maps $H^2_\alpha(G,V)_{(p)}$
isomorphically onto $H^2_{\alpha_p}(G_p,V)^{G/G_p}$, where $G/G_p$ acts through
the conjugation action of $G$ on the pair $(G_p,V)$
\cite[Chapter~III, Corollary~8.4]{Bro}. The quotient $G/G_p$ is represented by
the elements of $G_{p'}$. An element $k\in G_{p'}$ centralizes $G_p$, so its
conjugation action on the pair $(G_p,V)$ is the identity on $G_p$ and $\alpha_k$
on $V$. Hence $k$ acts on $H^2_{\alpha_p}(G_p,V)$ by
$[\varepsilon']\mapsto[\alpha_k\circ\varepsilon']$, as described before Theorem~\ref{nilp}, and
$H^2_{\alpha_p}(G_p,V)^{G/G_p}=H^2_{\alpha_p}(G_p,V)^{G_{p'}}$. Also,
$H^2_{\alpha_p}(G_p,V)$ is annihilated by $|G_p|$, so it is a $p$-group, and
$\res^G_{G_p}$ maps the $\ell$-primary component of $H^2_\alpha(G,V)$ to $1$ for
every prime $\ell\neq p$. Therefore the product of the maps $\res^G_{G_p}$ is an
isomorphism
$$
  H^2_\alpha(G,V)=\prod_{p\mid |G|}H^2_\alpha(G,V)_{(p)}\longrightarrow
  \prod_{p\mid |G|}H^2_{\alpha_p}(G_p,V)^{G_{p'}} .
$$
\item Each $G_p$ is characteristic in $G$, since it is the unique Sylow
$p$-subgroup. So every $\psi\in\Aut(G)$ restricts to automorphisms
$\psi_p\in\Aut(G_p)$, and $\psi$ is determined by the family $(\psi_p)_p$.
Conversely, every family $(\psi_p)_p$ with $\psi_p\in\Aut(G_p)$ defines an
automorphism of $G=\prod_pG_p$. If $\alpha\circ\psi=\alpha$, then restriction to
$G_p$ gives $\alpha_p\circ\psi_p=\alpha_p$. Conversely, if
$\alpha_p\circ\psi_p=\alpha_p$ for every $p$, write $g=\prod_pg_p$ with
$g_p\in G_p$. Then $\alpha_{\psi(g)}=\prod_p\alpha_{\psi_p(g_p)}
=\prod_p\alpha_{g_p}=\alpha_g$. Hence
$\Aut_\alpha(G)=\prod_p\Aut_{\alpha_p}(G_p)$.

Let $\psi\in\Aut_\alpha(G)$. On $2$-cocycles, $(\psi^*\varepsilon)(g,h)=\varepsilon(\psi(g),\psi(h))$.
As $\psi(G_p)=G_p$ and $\psi|_{G_p}=\psi_p$, restriction commutes with pullback,
that is $\res^G_{G_p}(\psi^*c)=\psi_p^*(\res^G_{G_p}c)$ for
$c\in H^2_\alpha(G,\Kx)$. For $k\in G_{p'}$ and a $2$-cocycle $\varepsilon'$ on
$G_p$ we have $\psi_p^*(\alpha_k\circ\varepsilon')=\alpha_k\circ\psi_p^*\varepsilon'$, so
$\psi_p^*$ commutes with the action of $G_{p'}$ and preserves the invariants.
Hence the isomorphism of (i) is equivariant.
\item By \cite[Theorem~3.5]{GR}, the isometry classes are the
$\Aut_\alpha(G)$-orbits on $H^2_\alpha(G,\Kx)$. By (i) and (ii), these orbits
correspond to the orbits of $\prod_p\Aut_{\alpha_p}(G_p)$ on
$\prod_pH^2_{\alpha_p}(G_p,\Kx)^{G_{p'}}$, where each factor acts on its own
component. These orbits are the products of the orbits of the factors.
\item $(\Rightarrow)$ By \cite[Lemma~3.2]{GR}, an
isometry give an isomorphism $\psi\colon G\to G'$ with
$\beta\circ\psi=\alpha$ and $[\varepsilon]=\psi^*[\varepsilon']$. It maps the Sylow
$p$-subgroup $G_p$ onto the Sylow $p$-subgroup $G'_p$. Let $\psi_p$ be its
restriction to $G_p$. Restriction to $G_p$ gives
$\beta_p\circ\psi_p=\alpha_p$ and $[\varepsilon_p]=\psi_p^*[\varepsilon'_p]$. By
\cite[Lemma~3.1]{GR}, the crossed products of the Sylow $p$-subgroups
are Hamming isometric.

$(\Leftarrow)$ For every $p$, \cite[Lemma~3.2]{GR} gives an isomorphism
$\psi_p\colon G_p\to G'_p$ with $\beta_p\circ\psi_p=\alpha_p$ and
$[\varepsilon_p]=\psi_p^*[\varepsilon'_p]$. Then $\psi=\prod_p\psi_p$ is an isomorphism
$G\to G'$ with $\beta\circ\psi=\alpha$, as in (ii). The class
$[\varepsilon](\psi^*[\varepsilon'])^{-1}\in H^2_\alpha(G,\Kx)$ restricts trivially to every
Sylow subgroup $G_p$, so it is trivial by (i). Hence $[\varepsilon]=\psi^*[\varepsilon']$, and
\cite[Lemma~3.1]{GR} shows that the two crossed products are Hamming
isometric.\qedhere
\end{enumerate}
\end{proof}

The next example shows why we must take the $G_{p'}$-invariant
classes in Theorem~\ref{nilp}(i), even when $G$ is cyclic.

\begin{example}\label{c6}
Let $K=\FF_4$ and $G=C_3\times C_2\cong C_6$. For the trivial action,
$H^2(G,\Kx)\cong\Kx/(\Kx)^6\cong C_3$. Hence there are two Hamming
isometry classes \cite[Corollary~4.5]{GR}.

Now let $C_3$ act trivially on $K$ and let the generator of $C_2$ act
by $a\mapsto a^2$. By Theorem~\ref{nilp}(i), the $3$-primary component
of $H^2_\alpha(G,\Kx)$ is isomorphic to $H^2(C_3,\Kx)^{C_2}$.
Since $C_3$ acts trivially and $|\Kx|=3$, we have
$H^2(C_3,\Kx)\cong\Kx/(\Kx)^3\cong\Kx$ \cite[equation~(44)]{GR}. The generator of $C_2$ sends each class $z$
to $z^2$. It interchanges the two nontrivial classes. Hence
$$
 H^2(C_3,\Kx)^{C_2}\cong\{z\in\Kx\mid z^2=z\}=\{1\}.
$$
The $2$-primary component is also trivial, since
$H^2_{\alpha_2}(C_2,\Kx)\cong
\FF_2^\times/\Nm_{\FF_4/\FF_2}(\Kx)=1$.
It follows that $H^2_\alpha(G,\Kx)=1$. The number of Hamming isometry
classes drops from two to one because $C_2$ now fixes only the trivial
class in $H^2(C_3,\Kx)$.
\end{example}

\begin{remark}
Let $P$ be a Sylow $p$-subgroup of any finite group $G$, and let
$\alpha_P=\alpha|_P$. By \cite[Chapter~III, Theorem~10.3]{Bro},
$\res^G_P$ maps $H^2_\alpha(G,\Kx)_{(p)}$ isomorphically onto the
$G$-invariant elements of $H^2_{\alpha_P}(P,\Kx)$.
In Brown's terminology, a class $z\in H^2_{\alpha_P}(P,\Kx)$ is
\emph{$G$-invariant} if
$$
  \res^P_{P\cap gPg^{-1}}z
  =\res^{gPg^{-1}}_{P\cap gPg^{-1}}(g\cdot z)
  \qquad (g\in G).
$$
Here $g\cdot z$ is the class on $gPg^{-1}$ obtained by conjugating
$P$ by $g$ and applying $\alpha_g$ to the coefficients.
For injectivity see also \cite[Proposition~3.1.15(1)]{Weiss}.
In general, $\Aut_\alpha(G)$ need not split as in
Theorem~\ref{nilp}(ii), so one cannot always compute the orbits prime by prime.
\end{remark}

\section{Abelian groups with a faithful cyclic factor}\label{cyclicfactor}

Let $A=\langle g\rangle\times\langle h\rangle\cong C_n\times C_m$ with $n,m\ge1$.
Suppose that $\alpha_g$ has order $n$ and $\alpha_h=\Id_K$.
Then $F=K^{\alpha_g}$, $[K:F]=n$ and $N=\langle h\rangle$.
If $\gcd(n,m)=1$, then $A$ is cyclic and the finite-field classification
follows from \cite[Theorem~4.4]{GR}. We allow arbitrary $n$ and $m$.

For $\lambda,\mu\in\Ftimes$ define
$$
  \varepsilon_{\lambda,\mu}\bigl(g^ih^k,g^jh^l\bigr)=\lambda^{\lfloor (i+j)/n\rfloor}
  \mu^{\lfloor (k+l)/m\rfloor}\qquad (0\le i,j<n,\ 0\le k,l<m),
$$
and put $R_A(\lambda,\mu)=K^{\varepsilon_{\lambda,\mu}}_\alpha A$.
The two factors are the cyclic cocycles
of \cite[equation~(40)]{GR} pulled back along the projections of $A$.
Both take values in $\Ftimes$, so their product is a normalized
$2$-cocycle for $\alpha$. For a trivial action, Duarte et al. \cite[Proposition~3.1]{DFPM} use a product of cyclic
cocycles to describe commutative twisted group algebras of finite
abelian groups. Here $\alpha_g$ has order $n$.

For $n,m>1$, the multiplication
rule \eqref{mult} gives
$$
  u_{g^ih^k}=u_g^iu_h^k,\qquad u_gu_h=u_hu_g,\qquad
  u_g^n=\lambda,\qquad u_h^m=\mu.
$$
If $n=1$ or $m=1$, the cocycle is independent of $\lambda$ or $\mu$,
respectively. We set each redundant parameter equal to $1$ when using the
power relations.

For $t\in\ZZ$ and $s\in\ZZ_{>0}$, let $[t]_s$ be the least nonnegative residue
of $t$ modulo $s$.

\begin{lemma}\label{basis}
Let $n,m>1$ and $\lambda',\mu'\in\Ftimes$. Let $R'$ be a ring containing
$K$ as a subring with the same identity. Suppose that $X,Y\in (R')^\times$
satisfy
$$
  X^n=\lambda',\qquad Y^m=\mu',\qquad XY=YX,\qquad
  Xa=\alpha_g(a)X,\qquad Ya=aY\quad(a\in K).
$$
If the elements $X^iY^k$, $0\le i<n$, $0\le k<m$, form a left $K$-basis
of $R'$, then the $K$-linear map
$$
  \Phi\colon R_A(\lambda',\mu')\longrightarrow R',
  \qquad u_{g^ih^k}\longmapsto X^iY^k
$$
is a ring isomorphism fixing $K$ pointwise.
\end{lemma}

\begin{proof}
The map $\Phi$ sends a basis to a basis and $1$ to $1$, so it is
bijective and fixes $K$ pointwise. Since $\lambda'$ and $\mu'$ are fixed
by $\alpha_g$, they commute with $X$ and $Y$. For $a,c\in K$,
$0\le i,j<n$ and $0\le k,l<m$, the given relations yield
$$
 (aX^iY^k)(cX^jY^l)
 =a\,\alpha_g^i(c)\,(\lambda')^{\lfloor(i+j)/n\rfloor}
 (\mu')^{\lfloor(k+l)/m\rfloor}X^{[i+j]_n}Y^{[k+l]_m}.
$$
By \eqref{mult}, this is $\Phi\bigl((a u_{g^ih^k})(c u_{g^jh^l})\bigr)$.
By distributivity, $\Phi$ preserves all products.
\end{proof}

\begin{theorem}\label{abelian}
Let $A=\langle g\rangle\times\langle h\rangle\cong C_n\times C_m$
act on $K$ as above, with $n,m\ge1$.
\begin{enumerate}[(i)]
\item Every normalized $2$-cocycle for $\alpha$ is cohomologous to some
$\varepsilon_{\lambda,\mu}$, and $[\varepsilon_{\lambda,\mu}]=[\varepsilon_{\lambda',\mu'}]$ if and
only if $\lambda'/\lambda\in\Nm_{K/F}(\Kx)$ and $\mu'/\mu\in(\Ftimes)^m$. Hence
$$
  H^2_\alpha(A,\Kx)\ \cong\ \Ftimes/\Nm_{K/F}(\Kx)\times\Ftimes/(\Ftimes)^m .
$$
\item The rings $R_A(\lambda,\mu)$ and $R_A(\lambda',\mu')$ are Hamming
isometric if and only if there are integers $c,j$ with $\gcd(c,m)=1$ and
$m\mid jn$ such that $\lambda'/(\lambda\mu^{jn/m})\in\Nm_{K/F}(\Kx)$ and
$\mu'/\mu^c\in(\Ftimes)^m$. If $K$ is finite and $q=|F|$, the number of Hamming
isometry classes is the number of positive divisors of $\gcd(m,q-1)$.

\end{enumerate}
\end{theorem}

\begin{proof}

If $n=1$, then $K=F$ and the ring is
$F[Y]/(Y^m-\mu)$. For $\gcd(c,m)=1$, the automorphism $h\mapsto h^c$ sends the class of $\mu$
in $\Ftimes/(\Ftimes)^m$ to the class of $\mu^c$
\cite[equations~(44) and~(50)]{GR}. For $m=1$ the ring is the cyclic algebra
$(K/F,\alpha_g,\lambda)$ and the only parameter is the norm class of
$\lambda$ \cite[equation~(44)]{GR}. These descriptions give (i) and (ii),
including $n=m=1$. We now assume $n,m>1$.

\begin{enumerate}[(i)]
\item Let $\varepsilon$ be a normalized $2$-cocycle and $R=K^\varepsilon_\alpha A$. Since
$\deg(u_gu_hu_g^{-1})=ghg^{-1}=h$, we have
$u_gu_hu_g^{-1}=\kappa u_h$ for a unique $\kappa\in\Kx$.
Since $\alpha_h=\Id_K$, the
element $u_h$ commutes with $K$. We show by induction on $j\ge1$ that
$$
  u_g^ju_hu_g^{-j}=c_j\,u_h,\qquad c_j=\prod_{i=0}^{j-1}\alpha_g^i(\kappa).
$$
This holds for $j=1$, and if it holds for $j$, then
$u_g^{j+1}u_hu_g^{-j-1}=u_g(c_ju_h)u_g^{-1}=\alpha_g(c_j)\kappa u_h=c_{j+1}u_h$.
The element $u_g^n$ is a homogeneous unit of degree $g^n=1$, so $u_g^n\in\Kx$,
and it commutes with $u_h$. So $c_n=1$. As $\alpha_g$ has order $n$ and generates
$\Gal(K/F)$, we have $c_n=\Nm_{K/F}(\kappa)$, and Hilbert's Theorem~90
\cite[Theorem~6.4.7]{Wei} gives $b\in\Kx$ with $\kappa=b/\alpha_g(b)$. Put $v=bu_h$. Then
$$
  u_gvu_g^{-1}=\alpha_g(b)\,\kappa\,u_h=bu_h=v ,
$$
so $u_g$ and $v$ commute. Put $\lambda=u_g^n$ and $\mu=v^m$. Both are homogeneous
units of degree $1$, so they lie in $\Kx$. As $u_g$ commutes with $\lambda$, we
have $\alpha_g(\lambda)u_g=u_g\lambda=\lambda u_g$, so $\alpha_g(\lambda)=\lambda$.
In the same way $\alpha_g(\mu)=\mu$, because $u_g$ commutes with $v$. As
$\alpha_h=\Id_K$, we get $\lambda,\mu\in F$. Put $X=u_g$ and $Y=v$. Since $u_h$ commutes with $K$, we have
$$
  X^iY^k=u_g^i(bu_h)^k=u_g^ib^ku_h^k=\alpha_g^i(b^k)\,u_g^iu_h^k\in\Kx u_{g^ih^k}.
$$
Thus the $X^iY^k$ form a left $K$-basis of $R$. Lemma~\ref{basis}
gives a ring isomorphism
$\Phi\colon R_A(\lambda,\mu)\to R$ which fixes $K$ pointwise and maps every basis
element of $R_A(\lambda,\mu)$ of degree $t$ into $\Kx u_t$. By \eqref{scale}, $\varepsilon_{\lambda,\mu}=\varepsilon\cdot\cb\delta$
for some $\delta$, that is, $\varepsilon$ is cohomologous to $\varepsilon_{\lambda,\mu}$.

Next we prove the criterion. We write $(\widetilde u_t)_{t\in A}$ for the basis of
$R_A(\lambda',\mu')$ and $(u_t)_{t\in A}$ for the basis of $R_A(\lambda,\mu)$.

$(\Leftarrow)$ Let $\lambda'=\lambda\Nm_{K/F}(a)$ and $\mu'=\mu b^m$ with $a\in\Kx$
and $b\in\Ftimes$. In $R_A(\lambda,\mu)$ put $X=au_g$ and $Y=bu_h$. As
$\alpha_g(b)=b$, the units $X$ and $Y$ commute. Also,
$X^n=a\,\alpha_g(a)\cdots\alpha_g^{n-1}(a)\,u_g^n=\Nm_{K/F}(a)\lambda=\lambda'$,
$Y^m=b^m\mu=\mu'$, and $X^iY^k\in\Kx u_{g^ih^k}$. By Lemma~\ref{basis}, there is a ring
isomorphism $R_A(\lambda',\mu')\to R_A(\lambda,\mu)$ which fixes $K$ pointwise and maps
$\widetilde u_t$ into $\Kx u_t$. As before, this gives
$[\varepsilon_{\lambda',\mu'}]=[\varepsilon_{\lambda,\mu}]$.

$(\Rightarrow)$ Suppose that $\varepsilon_{\lambda',\mu'}=\varepsilon_{\lambda,\mu}\cdot\cb\delta$.
By \eqref{scale} there is a ring isomorphism
$\varphi\colon R_A(\lambda',\mu')\to R_A(\lambda,\mu)$ which fixes $K$ pointwise with
$\varphi(\widetilde u_g)=au_g$ and $\varphi(\widetilde u_h)=bu_h$, where
$a=\delta(g)$ and $b=\delta(h)$. As $\widetilde u_g$ and $\widetilde u_h$ commute,
$$
  a\,\alpha_g(b)\,u_gu_h=\varphi(\widetilde u_g)\varphi(\widetilde u_h)
  =\varphi(\widetilde u_h)\varphi(\widetilde u_g)=b\,a\,u_hu_g=a\,b\,u_gu_h ,
$$
so $\alpha_g(b)=b$ and $b\in\Ftimes$. Then
$\lambda'=\varphi(\widetilde u_g^n)=(au_g)^n=\Nm_{K/F}(a)\lambda$ and
$\mu'=\varphi(\widetilde u_h^m)=(bu_h)^m=b^m\mu$.

Finally, $\varepsilon_{\lambda,\mu}\varepsilon_{\lambda',\mu'}=\varepsilon_{\lambda\lambda',\mu\mu'}$,
so $(\lambda,\mu)\mapsto[\varepsilon_{\lambda,\mu}]$ is a homomorphism
$\Ftimes\times\Ftimes\to H^2_\alpha(A,\Kx)$. It is onto by the first part, and its
kernel is $\Nm_{K/F}(\Kx)\times(\Ftimes)^m$ by the criterion. This gives the
stated isomorphism.
\item By \cite[Theorem~3.5]{GR}, the isometry classes are the orbits of
$\Aut_\alpha(A)$ on $H^2_\alpha(A,\Kx)$, where $\psi$ acts by the pullback
$(\psi^*\varepsilon)(t,t')=\varepsilon(\psi(t),\psi(t'))$. Let $\psi\in\Aut_\alpha(A)$. As
$\alpha\circ\psi=\alpha$, the automorphism $\psi$ maps $N=\ker\alpha=\langle h\rangle$
onto itself, so $\psi(h)=h^c$ with $\gcd(c,m)=1$. Write $\psi(g)=g^ah^j$. Then
$\alpha_g=\alpha_{\psi(g)}=\alpha_g^a$, so $a\equiv1\pmod n$ and $\psi(g)=gh^j$.
As $\psi(g)$ has order $n$ and $(gh^j)^n=h^{jn}$, we get $m\mid jn$. Conversely,
let $c,j$ be integers with $\gcd(c,m)=1$ and $m\mid jn$. Then $gh^j$ and $h^c$
commute, their orders divide $n$ and $m$, and they generate $A$. So $g\mapsto
gh^j$, $h\mapsto h^c$ defines an automorphism $\psi$ of $A$, and
$\alpha\circ\psi=\alpha$.

Fix such $\psi$. In $R_A(\lambda,\mu)$ put $X=u_gu_h^j$ and $Y=u_h^c$. These units
commute, $Xa=\alpha_g(a)X$ and $Ya=aY$ for $a\in K$, and
$$
  X^n=u_g^nu_h^{jn}=\lambda\mu^{jn/m},\qquad Y^m=\mu^c .
$$
The element $X^iY^k$ lies in $\Kx u_{\psi(g^ih^k)}$, so these elements form a
$K$-basis. Put $\lambda'=\lambda\mu^{jn/m}$ and $\mu'=\mu^c$. By Lemma~\ref{basis}, there is
a ring isomorphism $\Phi\colon R_A(\lambda',\mu')\to R_A(\lambda,\mu)$ which fixes $K$
pointwise and satisfies $\Phi(\widetilde u_t)=\delta(t)u_{\psi(t)}$ for some
$\delta\colon A\to\Kx$. Applying $\Phi$ to
$\widetilde u_t\widetilde u_{t'}=\varepsilon_{\lambda',\mu'}(t,t')\widetilde u_{tt'}$ and
using $\alpha_{\psi(t)}=\alpha_t$, we get
$\varepsilon_{\lambda',\mu'}=(\psi^*\varepsilon_{\lambda,\mu})\cdot\cb\delta$. Hence
$\psi^*[\varepsilon_{\lambda,\mu}]=[\varepsilon_{\lambda\mu^{jn/m},\mu^c}]$, and the first
claim follows from (i).

Let $K$ be finite. Then the norm is onto, so by (i) the class of
$\varepsilon_{\lambda,\mu}$ depends only on the class of $\mu$ in $\Ftimes/(\Ftimes)^m$,
which is a cyclic group of order $d=\gcd(m,q-1)$. The automorphism $\psi$ acts on
it by $\mu\mapsto\mu^c$. The reduction map $(\ZZ/m\ZZ)^\times\to(\ZZ/d\ZZ)^\times$
is onto. Indeed, if $c_0$ is prime to $d$ and $t$ is the product of the primes
that divide $m$ but not $c_0$, then $c_0+dt$ is prime to $m$ and congruent to
$c_0$ modulo $d$. Two elements of a cyclic group of order $d$ lie in one orbit of
$(\ZZ/d\ZZ)^\times$, acting by powers, if and only if they generate the same
subgroup. So the orbits correspond to the subgroups, that is to the positive
divisors of $d$.\qedhere
\end{enumerate}
\end{proof}

\begin{remark}\label{degrees}
Let $R=R_A(\lambda,\mu)$ and $\widetilde R=R_A(\lambda',\mu')$.
Since $R_1=K$ and $a\in K$ commutes with every $u_t$ exactly when
$a\in F$, we have $Z(R)\cap R_1=F$. Every nonzero homogeneous element
is a unit. Thus $R$ is a graded-central-division algebra over $F$
\cite[Section~1.1]{EK}. For finite $F$ and an abelian grading group, Elduque and Kochetov classify these algebras
up to graded $F$-algebra isomorphism \cite[Corollary~5.10]{EK}.

An $F$-algebra isomorphism $\varphi\colon\widetilde R\to R$ is graded
\cite{EK} precisely when
$$
 \varphi(\widetilde R_t)=R_t\quad(t\in A),\qquad
 \widetilde R_t=K\widetilde u_t,\quad R_t=Ku_t.
$$
Thus $\deg(\varphi(z))=\deg(z)$ for every nonzero homogeneous $z$.
In particular, $\varphi(K)=K$. Since $\Gal(K/F)=\langle\alpha_g\rangle$, we have
$\varphi|_K=\alpha_g^i$ for some $i$. Since $A$ is abelian, conjugation by $u_g^{-i}$
preserves each $R_t$. Hence $z\mapsto u_g^{-i}\varphi(z)u_g^i$ is graded
and fixes $K$ pointwise. By \eqref{scale}, a graded $F$-algebra
isomorphism exists exactly when the two cocycles are cohomologous.

For finite $F$ of order $q$, Theorem~\ref{abelian}(i) therefore gives
$d=\gcd(m,q-1)$ graded isomorphism classes in this family.
A Hamming isometry may send degree $t$ to $\psi(t)$ with
$\psi\in\Aut_\alpha(A)$. By Theorem~\ref{abelian}(ii), there is one
Hamming isometry class for each positive divisor of $d$.

For example, take $A=C_3\times C_3$, $K=\FF_{64}$,
$\alpha_g(a)=a^4$ and $\alpha_h=\Id_K$. Then $F=\FF_4$ and $d=3$.
There are three graded isomorphism classes and two Hamming isometry classes.
Choose $\mu\in\Ftimes$ of order $3$. Since $(\Ftimes)^3=\{1\}$ and
$\mu\ne\mu^{-1}$, the pairs $(1,\mu)$ and $(1,\mu^{-1})$ give distinct
graded isomorphism classes. Taking $j=0$ and $c=-1$ in
Theorem~\ref{abelian}(ii) gives a Hamming isometry between $R_A(1,\mu)$
and $R_A(1,\mu^{-1})$ with $\psi(g)=g$ and $\psi(h)=h^{-1}$.
\end{remark}

\section{Split metacyclic groups over finite fields}\label{metacyclic}

Our last main result concerns the split metacyclic groups
$$
  G_{n,m,k}=\langle x,y\mid x^n=y^m=1,\ xyx^{-1}=y^k\rangle\qquad
  (n,m,k\ge 1,\ k^n\equiv 1\pmod m),
$$
of order $nm$. Write $G=G_{n,m,k}$. For a prime power $q$, let $G$ act on
$K=\FF_{q^n}$ by
$\alpha_y=\Id_K$ and $\alpha_x(a)=a^q$. Then $N=\langle y\rangle$, $F=\FF_q$ and
$G_{n,m,k}/N\cong\Gal(K/F)$. Every action of $G_{n,m,k}$ on a finite field with
kernel $\langle y\rangle$ has this form after replacing $x$ by a suitable power
$x^j$ with $\gcd(j,n)=1$, which changes $k$ into $k^j$, as verified below. Put
$$
  E=\sum_{j=0}^{n-1}q^{n-1-j}k^j,\qquad w=\frac{k^n-1}{m},
$$
so that $(q-k)E=q^n-k^n$ and $(q-k)E+mw=q^n-1$. The integer $q-k$ may be zero
or negative, and we let $g=\gcd(m,q-k)\ge1$ be the positive greatest common
divisor of $m$ and $q-k$. As $g$ divides $q-k$ and $m$, it divides $q^n-1$. For
$\mu,\kappa\in\Kx$ with
\begin{equation}\label{P}
  \kappa^m=\mu^{q-k},\qquad \kappa^E\mu^w=1,
\end{equation}
let $S_\mu=K[Y]/(Y^m-\mu)$, let $\tau$ be the ring automorphism of $S_\mu$ with
$\tau(a)=a^q$ for $a\in K$ and $\tau(Y)=\kappa Y^k$,
and put
$$
  R_G(\mu,\kappa)=S_\mu[X,\tau]/(X^n-1),
$$
where $S_\mu[X,\tau]$ is the skew polynomial ring with $Xs=\tau(s)X$ for
$s\in S_\mu$. For a normalized $2$-cocycle $\varepsilon$ define $\mu_\varepsilon,\kappa_\varepsilon\in\Kx$
by $u_y^m=\mu_\varepsilon$ and $u_xu_yu_x^{-1}=\kappa_\varepsilon u_y^k$ in
$K^\varepsilon_\alpha G_{n,m,k}$.

Every element of $G$ can be written uniquely as $x^iy^j$ with $0\le i<n$ and
$0\le j<m$. Since $y^jx^r=x^ry^{jk^{n-r}}$, we obtain
\begin{equation}\label{metaprod}
  x^iy^j\cdot x^ry^s=x^{[i+r]_n}\,y^{[jk^{n-r}+s]_m}
  \qquad (0\le i,r<n,\ 0\le j,s<m).
\end{equation}

For each pair $(\mu,\kappa)$ satisfying \eqref{P}, put
$$
  \eta(\mu,\kappa)=\mu^{(q-k)/g}\kappa^{-m/g}.
$$
By \eqref{P}, $\eta(\mu,\kappa)^g=\mu^{q-k}\kappa^{-m}=1$.

\begin{theorem}\label{meta}
Let $G=G_{n,m,k}$ act on $K=\FF_{q^n}$ as above, and let $g=\gcd(m,q-k)$.
\begin{enumerate}[(i)]
\item For every pair $(\mu,\kappa)$ satisfying \eqref{P}, the ring
$R_G(\mu,\kappa)$ is a crossed product $K^{\varepsilon'}_\alpha G$ with
$w_{x^iy^j}=X^iY^j$ for $0\le i<n$ and $0\le j<m$. For every crossed
product $K^\varepsilon_\alpha G$, some pair $(\mu,\kappa)$ satisfying
\eqref{P} gives a Hamming isometry $R_G(\mu,\kappa)\to K^\varepsilon_\alpha G$
of the form $w_t\mapsto\delta(t)u_t$, where $\delta\colon G\to\Kx$.
\item The map
$$
  H^2_\alpha(G,\Kx)\longrightarrow\{a\in\Kx\mid a^g=1\},
  \qquad [\varepsilon]\longmapsto\eta(\mu_\varepsilon,\kappa_\varepsilon)
$$
is an isomorphism. In particular, $H^2_\alpha(G,\Kx)$ is cyclic of order $g$.
\item The Hamming isometry classes of the crossed products
$K^\varepsilon_\alpha G$ are in bijection with the positive divisors of
$\gcd(m,q-k)$. The divisor attached to a class is the multiplicative order
of the invariant in (ii). If $\omega$ is a generator of $\Kx$ and $d$ is a positive
divisor of $g$, then the ring $R_G(\omega^{Eg/d},\omega^{-wg/d})$ lies in the
class corresponding to $d$.

\end{enumerate}
\end{theorem}

\begin{proof}

We first justify the normal form of the action. Let
$\beta$ be an action of $G_{n,m,k}$ on a finite field $K'$ with kernel
$\langle y\rangle$, and put $F'=K'^{G_{n,m,k}}$ and $q=|F'|$. As in
Section~\ref{intro}, $\beta(G_{n,m,k})=\Gal(K'/F')$. This group is
isomorphic to $G_{n,m,k}/\langle y\rangle$, so it is cyclic of order $n$ and
generated by $\beta_x$. Hence $K'=\FF_{q^n}$, and $\beta_x=\phi^s$ with
$\gcd(s,n)=1$, where $\phi(a)=a^q$. Choose an integer $j\ge1$ with
$js\equiv1\pmod n$, and put $x'=x^j$. Then $\beta_{x'}=\phi$, $x'^n=1$,
$x'yx'^{-1}=y^{k^j}$ and $(k^j)^n\equiv1\pmod m$. As $\gcd(j,n)=1$, the elements
$x'$ and $y$ generate $G_{n,m,k}$. So $x\mapsto x'$, $y\mapsto y$ defines a
surjective homomorphism $G_{n,m,k^j}\to G_{n,m,k}$, which is an isomorphism
because both groups have order $nm$. Through this isomorphism, $\beta$ becomes
the action of Theorem~\ref{meta} for the parameters $(q,n,m,k^j)$.

From now on $K=\FF_{q^n}$ and $\alpha_x(a)=a^q$, so that $F=\FF_q$, and
we use the notation of Theorem~\ref{meta}. Put $Q=q^n-1$, and for $j\ge 0$ put
$E_j=\sum_{i=0}^{j-1}q^{j-1-i}k^i$, so that $E_0=0$, $E_n=E$ and
$E_{j+1}=qE_j+k^j$.

If $m=1$, the first relation in \eqref{P} gives $\kappa=\mu^{q-k}$,
and the second follows from $(q-k)E+w=Q$. Then $S_\mu=K$, and
$R_G(\mu,\kappa)=K_\alpha C_n\cong M_n(F)$. Every $2$-cocycle is cohomologically
trivial by surjectivity of the norm. This proves all parts of
Theorem~\ref{meta} for $m=1$, including the unique isometry class. In this case $Y=\mu$
in the polynomial presentation, while the normalized basis element $u_y=u_1$
is $1$. If $n=1$ and $m>1$, then $k=1+mw$, $E=1$ and
$\kappa=\mu^{-w}$. Thus $X=1$, $R_G(\mu,\kappa)=K[Y]/(Y^m-\mu)$ and
$\eta(\mu,\kappa)=\mu^{(q-1)/g}$. The cyclic norm formula and the power action
\cite[equations~(44) and~(50)]{GR} give (ii) and (iii). Indeed,
$\Kx/(\Kx)^m$ has order $g$, and $[\mu]\mapsto\mu^{(q-1)/g}$
identifies this quotient with the $g$-th roots of unity. For $d\mid g$,
taking $\mu=\omega^{g/d}$ gives $\eta(\mu,\kappa)=\omega^{(q-1)/d}$ of
order $d$. We now assume $n,m>1$.

Let $R=K^\varepsilon_\alpha G$, $U=u_y$ and $V=u_x$. As $\alpha_y=\Id_K$, the element
$U$ commutes with $K$, and $VaV^{-1}=a^q$ for $a\in K$. Since
$$
 \deg(VUV^{-1})=xyx^{-1}=y^k=\deg(U^k),
$$
there is a unique $\kappa_\varepsilon\in\Kx$ with
$VUV^{-1}=\kappa_\varepsilon U^k$. Also $U^m$ has
degree $y^m=1$, so $\mu_\varepsilon=U^m\in\Kx$. By \eqref{mult} and induction on
$j$, we have $U^j=\prod_{i=1}^{j-1}\varepsilon(y^i,y)\,u_{y^j}$ for $j\ge1$, and
$u_xu_y=\varepsilon(x,y)u_{xy}=\varepsilon(x,y)\varepsilon(y^k,x)^{-1}u_{y^k}u_x$ because
$xy=y^kx$. Hence
$$
  \mu_\varepsilon=\prod_{i=1}^{m-1}\varepsilon(y^i,y),\qquad
  \kappa_\varepsilon=\varepsilon(x,y)\,\varepsilon(y^k,x)^{-1}\prod_{i=1}^{k-1}\varepsilon(y^i,y)^{-1},
$$
and $\varepsilon\mapsto(\mu_\varepsilon,\kappa_\varepsilon)$ is a homomorphism from the group of
normalized $2$-cocycles for $\alpha$ to $\Kx\times\Kx$.

Next we show that $(\mu_\varepsilon,\kappa_\varepsilon)$ satisfies \eqref{P}. As
$\kappa_\varepsilon\in K$ commutes with $U$, conjugating $U^m=\mu_\varepsilon$ by $V$ gives
$$
  \mu_\varepsilon^q=VU^mV^{-1}=(\kappa_\varepsilon U^k)^m=\kappa_\varepsilon^mU^{km}
  =\kappa_\varepsilon^m\mu_\varepsilon^k ,
$$
which is the first relation. We show by induction on $j\ge0$ that
$V^jUV^{-j}=\kappa_\varepsilon^{E_j}U^{k^j}$. This holds for $j=0$, and if it holds for
$j$, then
$$
  V^{j+1}UV^{-j-1}=V\kappa_\varepsilon^{E_j}U^{k^j}V^{-1}
  =\kappa_\varepsilon^{qE_j}(\kappa_\varepsilon U^k)^{k^j}
  =\kappa_\varepsilon^{E_{j+1}}U^{k^{j+1}} .
$$
The element $V^n$ is a homogeneous unit of degree $x^n=1$, so
$V^n=\lambda_\varepsilon\in\Kx$. As $V$ commutes with $V^n$, we get
$\alpha_x(\lambda_\varepsilon)=\lambda_\varepsilon$, so $\lambda_\varepsilon\in F$. As
$\lambda_\varepsilon$ commutes with $U$, the case $j=n$ gives
$U=\kappa_\varepsilon^EU^{k^n}$. Since $k^n=1+mw$, we have
$U^{k^n}=U(U^m)^w=\mu_\varepsilon^wU$, and so $\kappa_\varepsilon^E\mu_\varepsilon^w=1$, which is
the second relation.

Conversely, let $(\mu,\kappa)\in\Kx\times\Kx$ satisfy \eqref{P}. Let
$\widetilde\tau$ be the ring endomorphism of $K[Y]$ with $\widetilde\tau(a)=a^q$
for $a\in K$ and $\widetilde\tau(Y)=\kappa Y^k$. It maps $Y^m-\mu$ to
$\kappa^mY^{km}-\mu^q$. Modulo $Y^m-\mu$ we have $Y^{km}\equiv\mu^k$, and
$\kappa^m\mu^k=\mu^q$ by \eqref{P}, so $\kappa^mY^{km}-\mu^q$ lies in the ideal
$(Y^m-\mu)$. Hence $\widetilde\tau$ induces a ring endomorphism $\tau$ of
$S_\mu=K[Y]/(Y^m-\mu)$. By the same induction as above,
$\tau^j(Y)=\kappa^{E_j}Y^{k^j}$ for $j\ge0$. So
$\tau^n(Y)=\kappa^EY^{k^n}=\kappa^E\mu^wY=Y$ by \eqref{P}, and
$\tau^n(a)=a^{q^n}=a$ for $a\in K$. As $S_\mu$ is generated by $K$ and $Y$, we get
$\tau^n=\Id_{S_\mu}$. In particular $\tau$ is an automorphism with inverse
$\tau^{n-1}$.

In the skew polynomial ring $S_\mu[X,\tau]$ we have $X^ns=\tau^n(s)X^n=sX^n$ for
$s\in S_\mu$, so $X^n-1$ is central and generates a two-sided ideal. As $X^n-1$
is monic, $R_G(\mu,\kappa)=\bigoplus_{i<n}S_\mu X^i$, and
$S_\mu=\bigoplus_{j<m}KY^j$. By the formula for $\tau^i(Y)$,
$X^iY^j=\tau^i(Y^j)X^i\in\Kx Y^{[jk^i]_m}X^i$, and $j\mapsto[jk^i]_m$ is a
bijection of $\{0,\dots,m-1\}$. So the elements $X^iY^j$, $0\le i<n$, $0\le j<m$,
form a left $K$-basis of $R_G(\mu,\kappa)$. They are units, since $X^n=1$ and
$Y^m=\mu\in\Kx$. Also $Xa=\alpha_x(a)X$ and $Ya=aY$ for $a\in K$, and
$Y^jX^r=X^r\tau^{-r}(Y^j)$ with $\tau^{-r}(Y^j)=\tau^{n-r}(Y^j)\in\Kx Y^{[jk^{n-r}]_m}$.
Hence, for $0\le i,r<n$ and $0\le j,s<m$,
$$
  (X^iY^j)(X^rY^s)\in\Kx\,X^{[i+r]_n}Y^{[jk^{n-r}+s]_m}.
$$
By \eqref{metaprod}, the elements $w_{x^iy^j}=X^iY^j$ satisfy
$w_tw_{t'}\in\Kx w_{tt'}$ and $w_ta=\alpha_t(a)w_t$ for $t,t'\in G$ and $a\in K$.
Define $\varepsilon'(t,t')\in\Kx$ by $w_tw_{t'}=\varepsilon'(t,t')w_{tt'}$. As $R_G(\mu,\kappa)$ is
associative and $w_1=1$, the map $\varepsilon'$ is a normalized $2$-cocycle for $\alpha$, and
$R_G(\mu,\kappa)$ is the crossed product $K^{\varepsilon'}_\alpha G$ with $u_t=w_t$. In it
$u_y=Y$ and $u_x=X$, so $(\mu_{\varepsilon'},\kappa_{\varepsilon'})=(\mu,\kappa)$.
\begin{enumerate}[(i)]
\item The first claim was proved above. Let $R=K^\varepsilon_\alpha G$, with $U$,
$V$, $\mu=\mu_\varepsilon$, $\kappa=\kappa_\varepsilon$ and $\lambda=\lambda_\varepsilon$ as above.
As the norm of an extension of finite fields is onto, there is $b\in\Kx$ with
$\Nm_{K/F}(b)=\lambda^{-1}$. Put $V'=bV$. Then
$V'^n=b\,\alpha_x(b)\cdots\alpha_x^{n-1}(b)\,V^n=\Nm_{K/F}(b)\lambda=1$, and
$V'UV'^{-1}=b(VUV^{-1})b^{-1}=\kappa U^k$, because $U$ commutes with $b$. The ring
homomorphism $K[Y]\to R$ which is the identity on $K$ and sends $Y$ to $U$ exists
because $U$ commutes with $K$. It maps $Y^m-\mu$ to $U^m-\mu=0$, so it induces a
ring homomorphism $\iota\colon S_\mu\to R$. We have $V'\iota(s)=\iota(\tau(s))V'$
for all $s\in S_\mu$, because the set of such $s$ is a subring of $S_\mu$ which
contains $K$ and $Y$. By the universal property of the skew polynomial ring
$S_\mu[X,\tau]$, there is a ring homomorphism $S_\mu[X,\tau]\to R$ which extends
$\iota$ and sends $X$ to $V'$. It vanishes on $X^n-1$, since $V'^n=1$. The
induced map $\Phi\colon R_G(\mu,\kappa)\to R$ fixes $K$ pointwise and sends $X^iY^j$
to $V'^iU^j$, which lies in $\Kx u_{x^iy^j}$. As the elements $V'^iU^j$ form a
$K$-basis of $R$, the map $\Phi$ is bijective. So $\Phi$ is a Hamming isometry of
the form $w_t\mapsto\delta(t)u_t$, and $\varepsilon'=\varepsilon\cdot\cb\delta$ for the
$2$-cocycle $\varepsilon'$ of $R_G(\mu,\kappa)$, by \eqref{scale}.

\item Let $P$ be the group of pairs $(\mu,\kappa)\in\Kx\times\Kx$ satisfying
\eqref{P}, and let $I=\{(a^m,a^{q-k})\mid a\in\Kx\}$. As $(q-k)E+mw=Q$ and
$a^Q=1$ for $a\in\Kx$, we have $I\le P$. We show that
$[\varepsilon]\mapsto(\mu_\varepsilon,\kappa_\varepsilon)I$ is a well defined injective
homomorphism $H^2_\alpha(G,\Kx)\to P/I$.

Let $\varepsilon$ and $\varpi$ be normalized $2$-cocycles, and let $\widetilde U$ and
$\widetilde V$ be the elements $u_y$ and $u_x$ of $K^{\varpi}_\alpha G$. Suppose
first that $\varpi=\varepsilon\cdot\cb\delta$. Equation~\eqref{scale} gives an
isomorphism $\varphi_\delta\colon K^{\varpi}_\alpha G\to K^\varepsilon_\alpha G$ fixing
$K$ pointwise with $\varphi_\delta(\widetilde U)=aU$ and
$\varphi_\delta(\widetilde V)=bV$, where $a=\delta(y)$ and $b=\delta(x)$. Applying
$\varphi_\delta$ to $\widetilde U^m=\mu_{\varpi}$ gives
$\mu_{\varpi}=(aU)^m=a^m\mu_\varepsilon$. Applying it to
$\widetilde V\widetilde U\widetilde V^{-1}=\kappa_{\varpi}\widetilde U^k$ gives
$$
  \kappa_{\varpi}(aU)^k=(bV)(aU)(bV)^{-1}=a^q\kappa_\varepsilon U^k
  =a^{q-k}\kappa_\varepsilon(aU)^k,
$$
so $\kappa_{\varpi}=a^{q-k}\kappa_\varepsilon$. Hence
$(\mu_{\varpi},\kappa_{\varpi})\in(\mu_\varepsilon,\kappa_\varepsilon)I$, and the map is well
defined. It is a homomorphism because $\varepsilon\mapsto(\mu_\varepsilon,\kappa_\varepsilon)$ is
one.

Conversely, suppose that
$(\mu_{\varpi},\kappa_{\varpi})=(a^m\mu_\varepsilon,a^{q-k}\kappa_\varepsilon)$ with
$a\in\Kx$. In $R_G(\mu_\varepsilon,\kappa_\varepsilon)$ the elements $X$ and $aY$ satisfy
$X^n=1$, $(aY)^m=\mu_{\varpi}$ and
$X(aY)X^{-1}=a^q\kappa_\varepsilon Y^k=\kappa_{\varpi}(aY)^k$. The argument of (i), with
$U$ and $V'$ replaced by $aY$ and $X$, gives a ring isomorphism
$R_G(\mu_{\varpi},\kappa_{\varpi})\to R_G(\mu_\varepsilon,\kappa_\varepsilon)$ which fixes $K$
pointwise and maps each $w_t$ into $\Kx w_t$. So the $2$-cocycles of these two rings
are cohomologous. By (i), they are cohomologous to $\varpi$ and to $\varepsilon$,
and hence $[\varpi]=[\varepsilon]$. So the map is injective. It is onto, because
every $(\mu,\kappa)\in P$ is $(\mu_{\varepsilon'},\kappa_{\varepsilon'})$ for the $2$-cocycle $\varepsilon'$ of
$R_G(\mu,\kappa)$.

We now compute $P/I$. Write $\Kx=\langle\omega\rangle$. Then
$(\omega^s,\omega^t)\in P$ if and only if $A(s,t)^{\mathsf T}\equiv 0\pmod Q$, where
$$
  A=\begin{pmatrix} q-k & -m\\ w & E\end{pmatrix},\qquad
  \det A=(q-k)E+mw=Q .
$$
So $P$ is isomorphic to the kernel of the endomorphism of $(\ZZ/Q\ZZ)^2$ given by
$A$. Its cokernel is $\ZZ^2/(A\ZZ^2+Q\ZZ^2)=\ZZ^2/A\ZZ^2$, because
$Q\ZZ^2=A\operatorname{adj}(A)\ZZ^2\subseteq A\ZZ^2$, and
$|\ZZ^2/A\ZZ^2|=|\det A|=Q$. As the kernel and the cokernel of an endomorphism of
a finite group have the same order, $|P|=Q$. Next, $g$ divides $m$ and $q-k$, so
it divides $Q$. The kernel of $a\mapsto(a^m,a^{q-k})$ is the group of $a\in\Kx$
with $a^m=a^{q-k}=1$, that is $a^g=1$, and it has order $g$. Hence $|I|=Q/g$ and
$|P/I|=g$.

Write $m=gm'$ and $q-k=gc'$. Then
$\eta(\mu,\kappa)=\mu^{c'}\kappa^{-m'}$ defines a homomorphism on $P$,
and $\eta(a^m,a^{q-k})=a^{gm'c'-gc'm'}=1$. Suppose that
$\eta(\mu,\kappa)=1$, that is $\mu^{c'}=\kappa^{m'}$. As
$\gcd(c',m')=1$, there are integers $u,v$ with $uc'+vm'=1$. Put
$b=\mu^v\kappa^u$. Then $b^{m'}=\mu^{vm'}\kappa^{um'}=\mu^{vm'}\mu^{uc'}=\mu$, and
in the same way $b^{c'}=\kappa$. The second relation in \eqref{P} gives
$b^{c'E+m'w}=b^{Q/g}=1$. As $\Kx$ is cyclic of order $Q$, it follows that
$b=a^g$ for some $a\in\Kx$. Hence $\mu=a^m$, $\kappa=a^{q-k}$ and
$(\mu,\kappa)\in I$. So $\eta$ induces an injective homomorphism from $P/I$
into the group of $g$-th roots of unity in $K$. Both groups have order $g$, so it
is an isomorphism. Composing it with the isomorphism
$H^2_\alpha(G,\Kx)\cong P/I$ gives (ii). The value is independent of the
positive representative of $k$ modulo $m$. Indeed, replacing $k$ by $k+hm$
replaces $\kappa$ by $\kappa\mu^{-h}$, leaving $\mu^{(q-k)/g}\kappa^{-m/g}$
unchanged after the two substitutions.

\item By \cite[Theorem~3.5]{GR}, the isometry classes are the
$\Aut_\alpha(G)$-orbits on $H^2_\alpha(G,\Kx)$. Let $\psi\in\Aut_\alpha(G)$. As
$\alpha\circ\psi=\alpha$, the automorphism $\psi$ maps $N=\langle y\rangle$ onto
itself, so $\psi(y)=y^c$ with $\gcd(c,m)=1$. Also,
$\alpha_{\psi(x)}=\alpha_x$, so $\psi(x)\in xN$, that is $\psi(x)=xy^b$ for some
$b$. Conversely, for every $c$ prime to $m$, the elements $x$ and $y^c$ satisfy
the defining relations of $G$ and generate $G$, so $x\mapsto x$, $y\mapsto y^c$
defines an element $\psi_c\in\Aut_\alpha(G)$.

Put $(\psi^*\varepsilon)(t,t')=\varepsilon(\psi(t),\psi(t'))$, and let
$(\widetilde u_t)_{t\in G}$ be the basis of $K^{\psi^*\varepsilon}_\alpha G$. As
$\alpha_{\psi(t)}=\alpha_t$, the $K$-linear map $\widetilde u_t\mapsto u_{\psi(t)}$
is a ring isomorphism $K^{\psi^*\varepsilon}_\alpha G\to K^\varepsilon_\alpha G$ which fixes
$K$ pointwise. The elements $u_{\psi(y)}$ and $U^c$ have the same degree, and so
do $u_{\psi(x)}$ and $VU^b$, so $u_{\psi(y)}=sU^c$ and $u_{\psi(x)}=rVU^b$ with
$r,s\in\Kx$. Applying this isomorphism to the relations that define
$\mu_{\psi^*\varepsilon}$ and $\kappa_{\psi^*\varepsilon}$, we get
$\mu_{\psi^*\varepsilon}=(sU^c)^m=s^m\mu_\varepsilon^c$ and
$$
  \kappa_{\psi^*\varepsilon}(sU^c)^k=(rVU^b)(sU^c)(rVU^b)^{-1}
  =r\,s^q\,(VUV^{-1})^c\,r^{-1}=s^q\kappa_\varepsilon^cU^{kc}
  =s^{q-k}\kappa_\varepsilon^c(sU^c)^k,
$$
because $U$ commutes with $K$. So $\kappa_{\psi^*\varepsilon}=s^{q-k}\kappa_\varepsilon^c$. As
$(s^m,s^{q-k})\in I$, the isomorphism of (ii) sends $[\psi^*\varepsilon]$ to the $c$-th
power of the image of $[\varepsilon]$. As in the proof of
Theorem~\ref{abelian}(ii), every unit modulo $g$ is the residue of a unit
modulo $m$, and two elements of a cyclic group of order $g$ lie in the same
orbit under the power maps if and only if they generate the same subgroup. Hence
the orbits correspond to the subgroups of a cyclic group of order $g$, that is to
the positive divisors of $g$.

Finally, let $\omega$ be a generator of $\Kx$, let $d$ be a positive divisor of
$g$, and put $h=g/d$, $\mu_d=\omega^{Eh}$ and $\kappa_d=\omega^{-wh}$. Then
$$
  \kappa_d^m\mu_d^{-(q-k)}=\omega^{-h(mw+(q-k)E)}=\omega^{-hQ}=1,\qquad
  \kappa_d^E\mu_d^w=\omega^{-whE+Ehw}=1,
$$
so $(\mu_d,\kappa_d)$ satisfies \eqref{P}. By (i), $(\mu_d,\kappa_d)$ is the
pair $(\mu_{\varepsilon'},\kappa_{\varepsilon'})$ of the $2$-cocycle $\varepsilon'$ of $R_G(\mu_d,\kappa_d)$, and
the image of $[\varepsilon']$ in (ii) is
$$
  \mu_d^{(q-k)/g}\kappa_d^{-m/g}=\omega^{h((q-k)E+mw)/g}=\omega^{Q/d},
$$
which has order $d$.

\end{enumerate}
\end{proof}

The image of $[\varepsilon]$ in Theorem~\ref{meta}(ii) does not depend on the
choice of the positive representative of $k\bmod m$. If $k'=k+hm$,
then $\gcd(m,q-k')=g$ and $u_y^{k'}=\mu_\varepsilon^h u_y^k$.
Thus $\kappa'_\varepsilon=\kappa_\varepsilon\mu_\varepsilon^{-h}$ and
$$
 \mu_\varepsilon^{(q-k')/g}(\kappa'_\varepsilon)^{-m/g}
 =\mu_\varepsilon^{(q-k)/g}\kappa_\varepsilon^{-m/g}.
$$

For ordinary split metacyclic group algebras over finite fields, Vedenev decomposes the algebra and describes its left
ideals when the characteristic does not divide the order of the normal
cyclic factor \cite[Theorems~1 and~2]{Ved}. Quinlan uses central extensions
to study projective representations of metacyclic groups \cite[Sections~2--3]{Quin}. Part (i) extends to metacyclic groups the description of cyclic crossed products
as quotients of skew polynomial rings over $K$ \cite[equation~(41)]{GR}, with $K$
replaced by the commutative ring $S_\mu$. For $k=1$, Theorem~\ref{meta}
recovers Theorem~\ref{abelian}(i) and (ii) over finite fields.
For $n=2$ and $k\equiv-1\pmod m$, it applies to the dihedral groups of
Example~\ref{dihedral} and also to even $m$ (Example~\ref{d8}).
For $n=1$, it gives the number of constacyclic ambient spaces in
\cite[Corollary~4.5]{GR}. Remark~\ref{semilinear} shows that the classes
in part (iii) remain the same if we allow field automorphisms on $K$.

\begin{example}\label{frob21}
Let $q=2$, $n=3$ and $m=7$, so that $K=\FF_8$, $F=\FF_2$ and $k\in\{2,4\}$. Both
$G_{3,7,2}$ and $G_{3,7,4}$ are Frobenius groups of order $21$, and in both $x$
acts on $K$ by $a\mapsto a^2$. As $|N|=7=|K|-1$, Corollary~\ref{coprime}
applies to neither. For $k=2$ we have $E=12$ and $w=1$, so \eqref{P} read
$\mu=\kappa^2$, and Theorem~\ref{meta} gives
$H^2_\alpha(G_{3,7,2},\Kx)\cong C_7$, the classes being represented by the rings
$R_G(\kappa^2,\kappa)$ with $\kappa\in\Kx$. There are two isometry classes, formed by
the skew group ring $R_G(1,1)$ and by the six rings $R_G(\kappa^2,\kappa)$ with
$\kappa\neq1$. Since $\Ftimes=\{1\}$, the only $2$-cocycle with values in $\Ftimes$
is the trivial one. So the rings $R_G(\kappa^2,\kappa)$ with $\kappa\neq1$, and all
the crossed products in their class, lie outside the setting of \cite{BBCW}.
Since $\gcd(|N|,|F|-1)=1$, the field $K$ cannot be replaced by $F$ in
Corollary~\ref{coprime}. For $k=4$ we get $\gcd(7,-2)=1$, so every crossed
product of $G_{3,7,4}$ for this action is isometric to the skew group ring,
although $\gcd(|N|,|K|-1)=7$.
\end{example}

\begin{example}\label{d8}
Let $q=3$, $n=2$, $m=4$ and $k=3$, so that $G=G_{2,4,3}\cong D_8$ acts on
$K=\FF_9=\FF_3(i)$, where $i^2=-1$, with $x$ acting by $a\mapsto a^3$. This is the
case $n=2$ and $k\equiv-1\pmod m$ of Theorem~\ref{meta} with $m$ even, which is
not covered by Example~\ref{dihedral}. Here $E=6$ and $w=2$, so \eqref{P}
reads $\kappa^4=1$ and $\kappa^6\mu^2=1$, that is $\kappa^4=1$ and $\mu=\pm\kappa$,
because $\kappa^{-1}=\kappa^3=\pm\kappa$. By Theorem~\ref{meta},
$H^2_\alpha(G,\Kx)$ is cyclic of order $\gcd(4,0)=4$, the isomorphism of part (ii)
sends the class of $R_G(\mu,\kappa)$ to $\kappa^{-1}$, and there are three isometry
classes, represented by $R_G(1,1)$, $R_G(1,-1)$ and $R_G(i,i)$. In
Theorem~\ref{coh}(iv), $M=\Hom(N,\Kx)$ is cyclic of order $4$, and
$\overline x$ sends $\chi$ to $\chi^9=\chi$, because $x^{-1}yx=y^3$ and
$\alpha_x$ raises the values to the power $3$. So $H^1(\Gbar,M)\cong\Hom(C_2,C_4)$
has order $2$, and the image of the restriction to $N$ has order $2$. Thus the
cyclic group $H^2_\alpha(G,\Kx)$ is a nonsplit extension of two groups of order
$2$, a fact that Theorem~\ref{coh} alone does not detect.

\end{example}

\begin{remark}\label{semilinear}
In Theorem~\ref{meta}, let $\varphi$ be a weight-preserving ring
isomorphism restricting to $\gamma\in\Aut(K)$. Since $\gamma$ commutes with $\alpha(G)$, the coefficientwise
map $C_\gamma:K^\varepsilon_\alpha G\to K^{\gamma\circ\varepsilon}_\alpha G$ is a
weight-preserving ring isomorphism, and $\varphi C_\gamma^{-1}$ fixes $K$
pointwise. Applying $\gamma$ to the structure constants sends $(\mu,\kappa)$ to
$(\gamma(\mu),\gamma(\kappa))$. The invariant in Theorem~\ref{meta}(ii)
satisfies
$\eta(\gamma(\mu),\gamma(\kappa))=\gamma(\eta(\mu,\kappa))$,
so its order is unchanged. By part (iii), each order already forms a single orbit under
isometries fixing $K$ pointwise. Thus allowing $\gamma$ gives the same
orbit partition. Taking $k=1$ gives the same conclusion for
Theorem~\ref{abelian}(ii) over finite fields.
\end{remark}

\begin{remark}\label{scope}
Theorem~\ref{meta} assumes that the kernel of the action is $\langle y\rangle$.
If $\alpha_x$ has order $e<n$, then the kernel $\langle x^e,y\rangle$ need not be
cyclic, and Theorem~\ref{meta} does not apply, but Theorem~\ref{coh} still applies. The nonsplit metacyclic
groups, such as the quaternion group of order $8$, are not of the form
$G_{n,m,k}$, and they are not covered by Theorem~\ref{meta} either.
\end{remark}

\begin{remark}\label{h1}
In the situation of Theorem~\ref{meta}, the groups $H^1_\alpha(G,\Kx)$ and
$H^2_\alpha(G,\Kx)$ have the same order. Indeed, $\Gbar\cong\Gal(K/F)$, so
$H^1(\Gbar,\Kx)=1$ by Hilbert's Theorem~90, and
$H^2(\Gbar,\Kx)\cong\Ftimes/\Nm_{K/F}(\Kx)=1$ by \cite[equation~(44)]{GR},
since the norm of an extension of finite fields is onto. Thus the inflation--restriction sequence
$$
  1\longrightarrow H^1(\Gbar,\Kx)\longrightarrow H^1_\alpha(G,\Kx)
  \longrightarrow H^1(N,\Kx)^{\Gbar}\longrightarrow H^2(\Gbar,\Kx)
$$
of \cite[Low Degree Terms~6.8.3]{Wei} gives $H^1_\alpha(G,\Kx)\cong M^{\Gbar}$, where
$M=\Hom(N,\Kx)$. An element $\chi\in M$ is determined by $t=\chi(y)$, which can
be any element of $\Kx$ with $t^m=1$. As $x^{-1}yx=y^{k^{n-1}}$, the action
defined before Theorem~\ref{coh} gives
$(\overline x\cdot\chi)(y)=\alpha_x\bigl(\chi(x^{-1}yx)\bigr)=t^{qk^{n-1}}$, and
$\Gbar$ is generated by $\overline x$. Since $k$ is prime to $m$, the map
$t\mapsto t^k$ is injective on the group of $m$-th roots of unity. So
$t^{qk^{n-1}}=t$ if and only if $t^{qk^n}=t^k$, that is $t^q=t^k$, because
$t^{k^n}=t$. Hence $M^{\Gbar}$ is isomorphic to the group of elements $t\in\Kx$
with $t^m=1$ and $t^{q-k}=1$. By B\'ezout's identity, these two conditions
together are equivalent to $t^g=1$. As $g$ divides $q^n-1$ and $\Kx$ is cyclic of
order $q^n-1$, there are exactly $g$ such elements. So
$|H^1_\alpha(G,\Kx)|=g=|H^2_\alpha(G,\Kx)|$.
\end{remark}

\end{document}